\documentclass{amsart}
\usepackage{tikz}
\usepackage{xcolor}
\usepackage{amssymb,latexsym,amsmath,extarrows,mathabx}
\usepackage{esint}
\usepackage{graphicx,mathrsfs}
\usepackage{hyperref,url}
\usepackage[shortlabels]{enumitem}
\usepackage{makecell}

\usepackage{pgf,tikz,pgfplots}
\usepackage{mathrsfs}
\usetikzlibrary{positioning}
\usetikzlibrary{patterns}
\usepackage{graphicx}

\usepackage{geometry}
\newcommand{\opd}{{\operatorname{d}}}

\newtheorem{theorem}{Theorem}[section]
\newtheorem{lemma}[theorem]{Lemma}

\newtheorem{proposition}[theorem]{Proposition}
\newtheorem{remark}[theorem]{Remark}

\newtheorem{corollary}[theorem]{Corollary}

\newtheorem{conjecture}[theorem]{Conjecture}

\numberwithin{equation}{section}

\allowdisplaybreaks[1]

\pgfplotsset{compat=1.18}

\title{$2$-rich Points for Lines on Cubic Threefold}
\author[C. Miao]{Changxing Miao} 
\address{School of Mathematics and Physics, University of Science and Technology Beijing, Beijing 100083, China} 
\email{miao\_changxing@ustb.edu.cn}
\author[R. Xie]{Rui Xie}
\address{The Graduate School of China Academy of Engineering Physics, Beijing 100088, China}
\email{xierui24@gscaep.ac.cn}
\begin{document}
    \begin{abstract}
        In this paper, we prove that the number of $2$-rich points for $L$ lines on cubic threefold $X$ is $\mathcal{O}(L^{4/3})$ if and only if $X$ does not contain affine plane and doubly ruled quadratic surface.
        A main ingredient in our proof is a point-curve incidence estimate in $\mathbb{C}^2$.
        Given a set of $m$ points and a set of $n$ algebraic curves with $k$ degrees of freedom, we prove that the number of point-curve incidences is $\mathcal{O}(m^{\frac{k}{2k-1}}n^{\frac{2k-2}{2k-1}}+m+n)$.
    \end{abstract}

    \maketitle
    
    \section{Introduction}
    In this paper, we study the $2$-rich points for lines on cubic threefold $X$.
    Here threefold denotes the hypersurface determined by the zero set of an irreducible non-zero polynomial in $\mathbb{C}^4$.
    Recall that if $\mathcal{L}$ is a set of $L$ lines, then a point $x$ is called $r$-rich point of $\mathcal{L}$ if there are at least $r$ lines in $\mathcal{L}$ pass through $x$.
    We denote the collection of $2$-rich points by $P_2(\mathcal{L})$.

    Here is our main result.
    \begin{theorem}\label{thm:cubic2rich}
        Suppose that $\mathcal{L}$ is a set of $L$ lines on cubic threefold $X$, we have 
        \[|P_2(\mathcal{L})|\lesssim L^{4/3}\]
        holds iff. $X$ does not contain affine plane and doubly ruled quadratic surface.
    \end{theorem}
    \subsection{Background}
    A classical example is that in $\mathbb{R}^2$ (or $\mathbb{C}^2$), we can have $\binom{L}{2}$ $2$-rich points for $L$ lines.
    In higher dimension, we can ask how the lines lie on algebraic variety if there are many $2$-rich points.
    We first recall following theorem due to Guth-Katz  \cite{zbMATH06383662,zbMATH06843455}.
    \begin{theorem}\label{thm:3d2rich}
        Suppose that $\mathcal{L}$ is a set of $L$ lines in $\mathbb{R}^3$ or $\mathbb{C}^3$, then either 
        \begin{itemize} 
            \item $|P_2(\mathcal{L})|\lesssim L^{3/2}$, or 
            \item there is a plane or  degree $2$ algebraic surface that contains at least $L^{1/2}$ lines in $\mathcal{L}$.
        \end{itemize}
    \end{theorem}
    In \cite{zbMATH06843455}, Guth also gave the following conjecture for higher dimension.
    \begin{conjecture}\label{conj:2richconj}
        Suppose that $\mathcal{L}$ is a set of $L$ lines in $\mathbb{C}^n$, then either 
        \begin{itemize} 
            \item $|P_2(\mathcal{L})|\lesssim L^{\frac{n}{n-1}}$, or 
            \item there is a dimension $2\leq m\leq n-1$ and a generically double-ruled aﬃne variety $Z$ of dimension $m$ so that Z contains at least $L^{\frac{m-1}{n-1}}$ lines of $\mathcal{L}$.
        \end{itemize}
    \end{conjecture}

    Even assuming this conjecture, an essential problem remains.
    Specifically, if all the lines are lying on a variety $X$, then the conjecture providing no further information about the number of $2$-rich points.
    Hence we need to give a classification for doubly ruled varieties.
    The classification theorem in $\mathbb{R}^3$ plays an essential role in \cite{zbMATH06383662}.
    \begin{theorem}\cite[Proposition 13.30]{zbMATH06603592}
        Let $X$ be an irreducible algebraic surface in $\mathbb{C}^3$.
        Suppose that $X$ is generically doubly ruled.
        Then $\deg X\leq 2$.
    \end{theorem}
    However, for higher dimension, generic doubly ruled varieties may have arbitrarily large degree.
    For example, there is a classical theorem that counts the dimension of lines on $X$ of degree $d$.
    \begin{theorem}\cite[Theorem 2.1]{zbMATH01248100}
        Let $X\subset\mathbb{C}\mathbb{P}^n$ be a generic hypersurface of degree $d$.
        Then 
        \[\begin{cases}\dim F(X)=2n-3-d,\quad d\leq 2n-3,\\ F(X)=\varnothing,\quad d>2n-3.\end{cases}\]
        Here $F(X)$ is the Fano scheme of lines.
    \end{theorem}
    In particular, by B\'ezout's theorem, there are $(n-1)!$ lines passing through a generic point on $X$ of degree $n-1$.
    Thus, even after excluding the classical obstructions, it remains necessary to investigate the incidence geometry of lines on higher dimensional doubly ruled varieties.

    \subsection{Examples}
    We give some examples of Theorem \ref{thm:cubic2rich}.
    Assume $X:=\{z\in\mathbb{C}^4:z_4=z_1z_2z_3\}$.
    Since it contains affine plane $\{z_1=z_4=0\}$, we can organize lines $\mathcal{L}$ as in the plane.
    Hence we can have $|P_2(\mathcal{L})|\sim L^2$.
    The next example is that $X:=\{z\in\mathbb{C}^4:z_3=z_1z_2+z_4^3\}$.
    It contains doubly ruled surface $Q=\{z\in\mathbb{C}^4:z_3=z_1z_2, z_4=0\}$.
    There are two type lines on $Q$:
    For each $a,b\in\mathbb{C}$,
    \[\ell_{1,a}:=\{(a,t,at,0):t\in\mathbb{C}\},\quad \ell_{2,b}=\{(t,b,bt,0):t\in\mathbb{C}\}.\]
    Each pair $\ell_{1,a},\ell_{2,b}$ has an intersection $(a,b,ab,0)$ on $Q$.
    Hence for $a\in\{1,\dots,L\}$, there are $\sim L^2$ $2$-rich points formed by $\{\ell_{j,a}\}_{j=1,2}$.
    These two examples show the necessity of $X$ does not contain affine plane and doubly ruled quadratic surface.

    Another example is the Fermat cubic threefold $X:=\{z\in\mathbb{C}^4:z_1^3+z_2^3+z_3^3+z_4^3=1\}$.
    It does not contain any affine plane and quadric surface.
    Hence Theorem \ref{thm:cubic2rich} gives $|P_2(\mathcal{L})|\lesssim L^{4/3}$ for lines on $X$.
    We remark that for Fermat cubic threefold, Guth \cite{zbMATH06843455} proved that $|P_2(\mathcal{L})|\lesssim L^{3/2}$ by randomly projecting $\mathcal{L}$ to $\mathbb{C}^3$ and using Theorem \ref{thm:3d2rich}.
    We will give a sketch of Guth's bound using hairbrush argument in subsection \ref{sub:strategy}.
    And the authors believe that the $4/3$ bound is still not sharp for Fermat cubic threefold.

    The last example is 
    \[X:=\{z\in\mathbb{C}^4:(z_2-z_1^2)(z_4-z_2^2)=(z_3-z_1z_2)(z_3-z_1z_2-1)\}.\]
    It's clear that $X$ is smooth cubic threefold who contains no plane and doubly ruled quadratic surface.
    Its projective closure $\bar{X}$ contains a singular point at $[0:0:0:0:1]$.
    Consider projection 
    \begin{align*} 
        \pi:\bar{X}&\dashrightarrow \mathbb{P}^3,\\
        [z_0:z_1:z_2:z_3:z_4]&\mapsto [z_0:z_1:z_2:z_3],
    \end{align*}
    which is birational.
    It is isomorphism except $Q=\{z_2=z_1^2\}\subset\mathbb{C}^3$, which means $X\setminus\pi^{-1}(Q)\cong \mathbb{C}^3\setminus Q$.
    Since $\pi$ is linear, every line avoiding $Q$ is mapped to line.
    We can construct the grid example on $\mathbb{C}^3\setminus Q$ with $N^3$ points and $N^3$ lines such that each point is contained in $\sim N$ lines.
    Then back to $X$, $N^3$ points becomes $N^3$ lines pointing in $z_4$ axis.
    Since $X$ do not contain plane, $N$ multiplicity for each point implies $N$ $2$-rich points on each line corresponding to this point.
    Thus there are $N^3$ lines with $\sim N^4$ $2$-rich points.

    We can construct this example explicitly.
    For integers $-N\leq a\leq -1$ and $1-N^2\leq b\leq N^2$, define lines 
    \[\ell_{a,b}:\begin{cases}z_2=az_1-b,\\ z_3=az_2-bz_1,\\ z_4=a(z_3-1)-bz_2.\end{cases}\]
    And for integers $1\leq c\leq N$ and $1\leq d\leq N^2$, write $\lambda=c+\frac{1}{c^2+d}$.
    Define lines 
    \[m_{c,d}:\begin{cases}z_2=cz_1+\lambda(z_1-c),\\ z_3=\lambda(z_2+d)-dz_1,\\ z_4=(\lambda^2-c^2-d)(z_2+d)-dz_2.\end{cases}\]
    We can check that $\ell_{a,b}$ and $m_{c,d}$ are on $X$ and 
    \[\ell_{a,b}\cap m_{c,d}=(c+t,at-d,(a\lambda-d)t-cd,a(\lambda^2-c^2-2d)t+d^2),\quad {\text{for }}t=\frac{c^2+d}{a-c-\lambda}\text{ and }b=ac+d.\]
    Thus there are $\sim N^3$ lines with $\gtrsim N^4$ $2$-rich points.
    Hence Theorem \ref{thm:cubic2rich} is sharp for cubic threefold.

    We remark that the last example is relied on the singular point at infinity.
    For smooth projective cubic threefold $Y\subset \mathbb{P}^4$, e.g. Fermat cubic threefold 
    \[Y:=\{z\in\mathbb{P}^4:z_0^3+z_1^3+z_2^3+z_3^3+z_4^3=0\},\]
    the sharp estimate of number of $2$-rich points for lines on $Y$ remains open.
    
    \subsection{Proof Strategy}\label{sub:strategy}
    For simplicity, we only consider smooth $X$ here.
    It's clear that for arbitrary lines in $\mathbb{C}^4$, the sharp bound is due to Szemer\`edi-Trotter
    \[2|P_2(\mathcal{L})|\leq \mathcal{I}(P_2(\mathcal{L}),\mathcal{L})\lesssim |P_2(\mathcal{L})|^{2/3}L^{2/3}+|P_2(\mathcal{L})|+L,\]
    which gives $|P_2(\mathcal{L})|\lesssim L^2$.
    To improve this trivial bound, we need to use the special structure of $\mathcal{L}$.

    We first show how to prove Guth's $3/2$ bound.
    By some classical reduction for cubic threefolds, it suffices to consider the first type lines on $X$.
    Roughly speaking, generic point on $X$ is contained in at most $6$ first type lines.
    We consider the hairbrush $\mathcal{H}(\ell):=\{\ell'\in\mathcal{L}:\ell'\neq\ell,\,\ell\cap \ell'\neq\varnothing\}$.
    Since $X$ does not contain plane, we have $|P_2(\mathcal{H}(\ell))|\leq \frac{3}{2}|\mathcal{H}(\ell)|$.
    By pigeonholing, there exists $\mathcal{L}'\subset\mathcal{L}$ such that $|P_2(\mathcal{L}')|\geq \frac{1}{2}|P_2(\mathcal{L})|$ and 
    \[|P_2(\mathcal{L}')\cap \ell|\geq \frac{|P_2(\mathcal{L})|}{2L}\]
    for any $\ell\in\mathcal{L}'$.
    Consider $\mathcal{H}'(\ell_0):=\mathcal{H}(\ell_0)\cap\mathcal{L}'$ for any $\ell_0\in\mathcal{L}'$, we have 
    \[\frac{|P_2(\mathcal{L})|}{2L}\left(\frac{|P_2(\mathcal{L})|}{2L}-1\right)\leq\sum_{\ell\in\mathcal{H}'(\ell_0)}|P_2(\mathcal{L}')\cap \ell|\leq 6|P_2(\mathcal{H}'(\ell_0))|+5|\mathcal{L}'|\leq 14 L,\]
    which gives $|P_2(\mathcal{L})|\lesssim L^{3/2}$.
    Here we use the fact that for fixed $\ell_0,m\in\mathcal{L}'$, there are at most $5$ lines on $X$ passing through both of them.

    To improve it, we introduce the Fano surface of lines on $X$.
    Roughly speaking, it gives a ``point-line duality'' for lines on $X$ under projective coordinates.
    The line $\ell$ is mapped into $[\ell]\in\mathbb{P}^9$ and the bristle of $\ell$ is mapped into shading of curve $C_\ell:=\overline{\{[m]\in\mathbb{P}^9:m\cap \ell\neq\varnothing, m\neq \ell\}}$.
    To count the number of $2$-rich points, it suffices to count the intersection of curves $\{C_\ell\}$.
    The fact that there are at most $5$ lines passing through distinct $\ell_0, m$ both is corresponding to fact that for $[\ell_0], [m]\in\mathbb{P}^9$, there are at most $5$ curves in $\{C_\ell\}$ containing them.
    By randomly projecting to $\mathbb{C}^2$, we can apply point-curve incidence estimate in $\mathbb{C}^2$ and obtain 
    \[|P_2(\mathcal{L})|\sim\mathcal{I}(P_2(\mathcal{L}),\mathcal{L})=\mathcal{I}(\{[\ell]\},\{C_\ell\})\lesssim L^{2/3}L^{2/3}+L+L,\]
    which gives $|P_2(\mathcal{L})|\lesssim L^{4/3}$.
    We will introduce this point-curve incidence estimate in next subsection.
    

    \subsection{Point-Curve Incidence Estimates}
    
    Assume $\mathcal{C}$ be a set of curves in $\mathbb{C}^2$ and $\mathcal{P}$ be a set of points in $\mathbb{C}^2$.
    We say $(\mathcal{P},\mathcal{C})$ has $k$ degree of freedom and multiplicity type $s$ iff. 
    \begin{itemize}
        \item For any $\mathcal{P}'\subset \mathcal{P}$ with size $k$, there are at most $s$ curves from $\mathcal{C}$ contain $\mathcal{P}'$.
        \item Any pair of curves from $\mathcal{C}$ intersect at most $s$ points in $\mathcal{P}$.
    \end{itemize}
    We first recall the point-curve incidence estimate proved in \cite{zbMATH06909499}.
    \begin{theorem}\label{thm:SSZ}
        For each $D,k,s\geq 1$ and $\varepsilon>0$, there is a $C=C_{\varepsilon,D,k,s}>0$ such that the following holds.
        Let $\mathcal{P}\subset\mathbb{C}^2$ be a set of $m$ points and let $\mathcal{C}$ be a set of $n$ complex algebraic curves of degree at most $D$.
        Suppose $(\mathcal{P},\mathcal{C})$ has $k$ degree of freedom and multiplicity type $s$, then 
        \[\mathcal{I}(\mathcal{P},\mathcal{C})\leq C(m^{\frac{k}{2k-1}+\varepsilon}n^{\frac{2k-2}{2k-1}}+m+n).\]
    \end{theorem}
    We can remove this $\varepsilon$-loss.
    \begin{theorem}\label{thm:incidence}
        Under the assumption of Theorem \ref{thm:SSZ}, we have
        \begin{equation}\label{eq:incidence}
            \mathcal{I}(\mathcal{P},\mathcal{C})\lesssim m^{\frac{k}{2k-1}}n^{\frac{2k-2}{2k-1}}+m+n.
        \end{equation}
    \end{theorem}
    We will prove it in Section \ref{sec:incidence} using the lifting technique in enumerative geometry; for example, there are $3264$ non-singular conics tangent to the $5$ given conics \cite[Example 9.1.9]{zbMATH01027930}.
    The authors have used the same technique in our previous paper \cite{miao2026szemereditrotterestimatefinitefield}.

    Roughly speaking, we use Veronese embedding to lift the points and curves from $\mathbb{C}^2$ to $\mathbb{C}^N$.
    Combining it with a broad-narrow argument, we can reduce the direction of lifted points to some global nonconcentration case, which means there are not too many points in $\mathcal{P}$ lie on any ``low degree'' $d$ alegbraic curve.
    By pigeonholing, we can reduce to the local concentrated case where there are a lot points along each curve of degree at most $D$ in $\mathcal{C}$.
    Thus there can not be too much $(Dd+1)$-rich curves in $\mathcal{C}$.
    This equals to (\ref{eq:incidence}).

    \subsection{Notations}
    Throghout this paper, we use $|A|$ to denote the number of elements of finite set $A$.
    For $A,B\geq 0$, we use $A\lesssim B$ to denote $A\leq CB$ for absolute (large) constant $C> 0$.
    And we use $A\sim B$ to mean $A\lesssim B$ and $B\lesssim A$.
    For function $P$, we denote the zero set of $P$ as $Z(P)$.
    We use $\mathbb{P}$ to denote the projective space over $\mathbb{C}$.
    We use $\bar{X}$ to denote the projective closure of affine variety $X$.
    We use ${\rm{Sing}}(X)$ to denote the singular locus of $X$.

    \section{Preliminares}\label{sec:pre}
    In this section, we assume $Y\subset \mathbb{P}^4$ be an irreducible cubic threefold.
    Denote $H_\infty$ as the hyperplane at infinity and put $X=Y\setminus H_\infty$.
    Moreover, we assume $X$ contains no affine plane and doubly ruled quadratic surface.
    \subsection{Basic Properties of Lines on Cubic Threefold}
    Let $\mathcal{L}$ be a set of $L$ lines on $X$.
    We introduce some basic properties used in this subsection.
    We first ask how many lines on $Y$ passing through a given affine point.
    Denote $X_{\rm{smooth}}$ as the smooth locus of $X$.
    Define
    \[E:=\{p\in X_{\rm{smooth}}: \text{infinitely many lines on }Y\text{ pass through }p\}\]
    to be the set of Eckardt points and 
    \[X^\circ:=X_{\rm{smooth}}\setminus E.\]
    By B\'ezout's theorem, we have following proposition.
    \begin{proposition}\cite{zbMATH05959482}\label{prop:basic}
        Suppose $Y$ be cubic threefold in $\mathbb{P}^4$, then following holds.
        \begin{enumerate}
            \item There are at most $30$ Eckardt points, i.e. $|E|\leq 30$.
            \item For each point $x\in X^\circ$, there are at most $6$ lines on $Y$ passing through it.
        \end{enumerate}
    \end{proposition}
    Since $X$ does not contain affine plane, the following lemma allows us to consider the $2$-rich points on $X^\circ$ only.
    \begin{lemma}\label{lem:red}
        Suppose $\mathcal{L}$ be a set of $L$ lines on $X$, then 
        \[|P_2(\mathcal{L})\setminus X^\circ|\leq L+|E|.\]
    \end{lemma}
    \begin{proof}
        By Proposition \ref{prop:basic}, it suffices to prove $|P_2(\mathcal{L})\cap {\rm{Sing}}(X)|\leq L$.

        For aribitary $\ell$, if $\ell\nsubseteq {\rm{Sing}}(X)$, then there exists $j\in\{1,2,3,4\}$ such that $\frac{\partial f}{\partial z_j}\big |_\ell\not\equiv 0$.
        Here $X=Z(f)$ for cubic polynomial $f$.
        By B\'ezout's theorem, $|\ell\cap {\rm{Sing}}(X)|\leq 2$.

        On the other hand, ${\rm{Sing}}(X)$ contains at most one line.
        This is because for any line $\ell$ such that $|\ell \cap {\rm{Sing}}(X)|=2$, then $\ell \subset X$.
        Thus if $\ell_0\subset {\rm{Sing}}(X)$ and $p\in{\rm{Sing}}(X)\setminus \ell_0$, then the plane spanned by $p$ and $\ell_0$ is contained in $X$, which is a contradiction.
        Hence if $\ell_0\subset {\rm{Sing}}(X)$, then $\ell_0={\rm{Sing}}(X)$.

        If $\mathcal{L}$ contains $\ell_0={\rm{Sing}}(X)$, then 
        \[|P_2(\mathcal{L})\cap {\rm{Sing}}(X)|\leq \sum_{\ell\in\mathcal{L}\setminus \{\ell_0\}}|\ell\cap \ell_0|\leq L-1.\]
        If $\mathcal{L}$ does not contain such $\ell_0$, then
        \[2|P_2(\mathcal{L})\cap {\rm{Sing}}(X)|\leq \sum_{\ell\in\mathcal{L}}|\ell\cap {\rm{Sing}}(X)|\leq 2L\]
    \end{proof}

    For any line $\ell$ on $X$, consider the hairbrush
    \[\mathcal{H}(\ell):=\{\ell'\subset Y:\ell'\neq\ell,\,\ell\cap\ell'\cap X^\circ\neq\varnothing\}.\]
    Here $\ell'$ runs over all lines on $Y$.
    Divide $\mathcal{L}$ into two classes 
    \[\mathcal{L}_1:=\{\ell\in\mathcal{L}: \ell \cap {\rm{Sing}}(Y)=\varnothing\},\quad \mathcal{L}_2:=\mathcal{L}\setminus\mathcal{L}_1.\]
    Since $X$ does not contain doubly ruled quadratic surface, we can prove that there are at most $5$ lines on $Y$ passing through two fixed lines in $\mathcal{L}_i$, $i=1,2$.
    \begin{proposition}\label{prop:bihbezout}
        For any fixed $i=1,2$, assume $\ell, m\in\mathcal{L}_i$ are two distinct lines on $X$. We have
        \[|\mathcal{H}(\ell)\cap\mathcal{H}(m)|\leq 5.\]
    \end{proposition}
    \begin{proof}
        Suppose $\ell\cap m= p\in X^\circ$ first.
        Since $Y$ is cubic, there are at most one more line contained the plane spanned by $\ell$ and $m$.
        If there is other lines passing through $p$, since $p\in X^\circ$, by Proposition \ref{prop:basic}, there are at most $4$ other lines pass through $p$.
        Hence $|\mathcal{H}(\ell)\cap\mathcal{H}(m)|\leq 5$.

        On the other hand, suppose $\ell$ and $m$ are skew.
        Let $H={\rm{span}}(\ell,m)\simeq \mathbb{P}^3$.
        Choose coordinate $[u:v]$ on $H$ such that $\ell=\{[u:0]\}$ and $m=\{[0:v]\}$ for $u,v\in\mathbb{C}^2$.
        And $H=\{w=0\}$ as a subspace of $\mathbb{P}^4$ under coordinate $[u:v:w]$ for $w\in\mathbb{C}$.
        The line $\ell_{u,v}$ passing through $[u:0]$ and $[0:v]$ can be written by $\ell_{u,v}=\{[su:tv]:[s:t]\in\mathbb{P}^1\}$.
        Let
        \[f^h(u,v,w)=A(u,v)+B(u,v)+w Q(u,v,w)\]
        be the homogeneous cubic polynomial defining $Y$.
        Here $A,B$ are bihomogeneous polynomials of bidegrees $(2,1),\, (1,2)$ respectively and $Q$ is a homogeneous quadratic polynomial.
        Hence $\ell_{u,v}\subset Y$ if and only if $A(u,v)=B(u,v)=0$.

        We claim that neither $A$ nor $B$ vanishes identically. 
        Suppose $A\equiv 0$.
        Then we can write 
        \[f^h(u,v,w)=u_1 Q_1(v)+u_2Q_2(v)+wQ(u,v,w),\]
        here $Q_1,Q_2$ are homogeneous quadratic polynomials.
        For every $[u:0]\in \ell$, since $Q$ and its partial derivatives are homogeneous, we have 
        \[\frac{\partial f^h}{\partial u_i}(u,0,0)=\frac{\partial f^h}{\partial v_i}(u,0,0)=0,\quad i=1,2.\]
        Moreover, $\frac{\partial f^h}{\partial w}(u,0,0)=Q(u,0,0)$.
        There exists $[u_0]\in\mathbb{P}^1$ such that $Q(u_0,0,0)=0$.
        Hence $\nabla f^h(u_0,0,0)=0$, which equals to $\ell\cap {\rm{Sing}}(Y)\neq \varnothing$.
        Hence $\ell, m\in\mathcal{L}_2$.
        Then there exists $[v_0]\in\mathbb{P}^1$ such that $[0:v_0:0]\in{\rm{Sing}}(Y)$.
        In particular, $Q_1(v_0)=Q_2(v_0)=0$.
        Then ${\rm{span}}(\ell,[0:v_0:0])\subset Y$.
        Since $\ell$ is affine line, its affine part is contained in $X$, which is a contradiction.
        Hence $A\not\equiv 0$.
        Similarly $B\not\equiv 0$.

        Next, we prove that $\gcd(A,B)=1$.
        Assume $\gcd(A,B)=D(u,v)$ with bidegree $(d_1,d_2)$.
        If $(d_1,d_2)=(1,0)$, then $D(u,v)=a_1u_1+a_2u_2$.
        Let $[u_0]\in\mathbb{P}^1$ be its unique zero.
        Then $A(u_0,v)=B(u_0,v)=0$ holds for any $[v]\in\mathbb{P}^1$.
        Thus ${\rm{span}}([u_0:0:0],m)\subset Y$, which is a contradiction.
        Similarly $(d_1,d_2)\neq (0,1)$.
        If $(d_1,d_2)=(1,1)$, by a linear change of variables, we can assume 
        \[D(u,v)=u_1v_2-u_2v_1.\]
        Hence $\{u_1v_2-u_2v_1=0,w=0\}\subset Y$, which contradicts to the fact that $X$ does not contain doubly ruled quadratic surface.
        Thus $\gcd(A,B)=1$.

        By bihomogeneous B\'ezout's theorem \cite[Example 4.9]{zbMATH06176082}, we have 
        \[|\mathcal{H}(\ell)\cap \mathcal{H}(m)|=|Z(A)\cap Z(B)|\leq 5.\]
    \end{proof}

    \subsection{Fano Surface of Lines}
    Recall a point $[u]\in\mathbb{P}^4$ is represented by a non-zero vector $u\in\mathbb{C}^5$.
    For distinct $[u],[v]\in\mathbb{P}^4$, the projective line $\ell_{u,v}$ passing through $[u], [v]$ is 
    \[\ell_{u,v}:=\{[su+tv]: (s,t)\in\mathbb{C}^2\setminus\{(0,0)\}\}.\]
    Then $\ell_{u,v}$ is related to the $2$-plane $W$ spanned by $u,v$ in $\mathbb{C}^5$.
    Denote this relation as $\ell=\mathbb{P}(W)$.
    Then the Fano surface for lines on $Y$ is defined by
    \[F(Y):=\{W\in {\mathrm{Gr}}(2,5):\ell=\mathbb{P}(W)\text{ is line on }Y\}.\]
    For $W$ spanned by linearly independent $u,v\in\mathbb{C}^5\setminus\{0\}$, let 
    \[p_{ij}:=\begin{vmatrix}u_i& u_j\\ v_i &v_j\end{vmatrix}.\]
    We have Pl\"ucker embedding 
    \[ {\rm{Gr}}(2,5)\hookrightarrow \mathbb{P}^9,\quad W\mapsto (p_{12}:p_{13}:p_{14}:p_{15}:p_{23}:\cdots: p_{45}).\]
    We write $[\ell]\in\mathbb{P}^9$ for this point.
    Then the hairbrush $\mathcal{H}[\ell]$ is corresponding to
    \[C_\ell:=\overline{\{[m]:m\in \mathcal{H}(\ell)\}}\subset F(Y).\]
    \begin{proposition}\cite[Lemma 6]{zbMATH02191021}
        For each affine line $\ell$ on $X$, $C_\ell$ is either empty or a algebraic curve of degree $\leq 15$.
    \end{proposition}
    By Proposition \ref{prop:bihbezout}, it's clear that $C_\ell$ and $C_m$ have at most $5$ intersection.
    \begin{corollary}\label{coro:25}
    Fix $i=1,2$.
    For distinct $\ell, m\in\mathcal{L}_i$, curves $C_\ell$ and $C_m$ have at most $5$ intersection,
    \[|C_\ell\cap C_m|\leq 5.\]
    \end{corollary}

    \section{Proof of Theorem \ref{thm:cubic2rich} assuming Theorem \ref{thm:incidence}}
    We have shown the necessity in the introduction.
    Now we assume $X$ does not contain affine plane and doubly ruled quadratic surface.
    We keep the notations used in Section \ref{sec:pre}.

    For $i,j\in\{1,2\}$, define 
    \[\mathcal{I}_{ij}=\{(\ell,m)\in\mathcal{L}_i\times\mathcal{L}_j:m\in\mathcal{H}(\ell)\}.\]
    Denote $\mu(p)$ as the number of lines in $\mathcal{L}$ passing through $p$.
    We have 
    \[2|P_2(\mathcal{L})\cap X^\circ|\leq \sum_{p\in P_2(\mathcal{L})\cap X^\circ}\mu(p)(\mu(p)-1)=\sum_{i,j=1}^2|\mathcal{I}_{ij}|.\]
    By Lemma \ref{lem:red}, it suffices to prove 
    \[|\mathcal{I}_{ij}|\lesssim L^{4/3},\quad 1\leq i,j\leq 2.\]

    Fix $i,j$.
    For $(\ell,m)\in\mathcal{I}_{ij}$, we have $[m]\in C_\ell$.
    Then $|\mathcal{I}_{ij}|$ is the number of incidence of points $\mathcal{P}:=\{[m]:m\in\mathcal{L}_j\}$ and curves $\mathcal{C}:=\{C_\ell:\ell\in\mathcal{L}_i\}$.
    Suppose two distinct $[m],[m']\in C_\ell$, then $\ell\in \mathcal{H}(m)\cap \mathcal{H}(m')$.
    By Proposition \ref{prop:bihbezout}, there are at most $5$ choices of $\ell$.
    Hence $(\mathcal{P},\mathcal{C})$ have $2$ degree of freedom and multiplicity type $5$.

    Now we choose projection to reduce the point-curve incidence in $\mathbb{P}^9$ to point-curve incidence in $\mathbb{C}^2$.
    We claim that there exists three linear forms $L_0,L_1,L_2$ in $\mathbb{C}^{10}$ such that the projection 
    \begin{align*} 
        \pi:\mathbb{P}^9&\to \mathbb{P}^2,\\
        [u]&\mapsto [L_0(u):L_1(u):L_2(u)].
    \end{align*}
    satisfies the following properties. 
    \begin{enumerate}
        \item For any two distinct $p,q\in\mathcal{P}$, we have $\pi(p)\neq\pi(q)$.
        \item For any two distinct $C_\ell, C_{\ell'}\in \mathcal{C}$, their image are distinct irreducible algebraic curves of degree $\leq 15$.
        \item For any $p\in\mathcal{P}$ and $C_\ell\in\mathcal{C}$, 
        \[p\in C_\ell\Leftrightarrow \pi(p)\in \pi(C_\ell).\]
    \end{enumerate}
    Assume $K:=Z(L_0)\cap Z(L_1)\cap Z(L_2)$. 

    Now we explain how to choose $L_0, L_1, L_2$.
    By rank-nullity theorem, $K\simeq\mathbb{P}^6$.
    For $p,q\in\mathbb{P}^9\setminus K$, $\pi(p)=\pi(q)\Leftrightarrow {\rm{span}}(p,q)\cap K\neq\varnothing$.
    To avoid $\pi(C_\ell)$ degenerate to point, we need add two distinct points on each $C_\ell$ that are not contained in any other curves.
    Denote $\mathcal{P}'$ as the union of $\mathcal{P}$ and all the additional points.
    We need to choose $K$ avoid following sets.
    \begin{itemize}
        \item All points and curves 
        \[\mathcal{P}'\cup \left(\bigcup C_\ell\right).\]
        This ensures $\pi$ is well-defined.
        \item All the lines joining two points 
        \[\bigcup_{p,q\in\mathcal{P}'} {\rm{span}}(p,q).\]
        This ensures $\pi$ is injective on $\mathcal{P}'$.
        \item All the cones generated by non-incident point-curve pairs 
        \[\bigcup_{\substack{p\in\mathcal{P}', C_\ell\in\mathcal{C}\\ p\notin C_\ell}}\bigcup_{q\in C_\ell} {\rm{span}}(p,q).\]
        This ensures that $\pi(p)\notin \pi(C_\ell)$ whenever $p\notin C_\ell$.
    \end{itemize}
    Since $\mathcal{P}'$ and $\mathcal{C}$ is finite, all these sets has dimension at most $2$.
    Thus we can choose such $L_0, L_1, L_2$.
    It's clear that $(1), (3)$ hold for $\pi$ by our choices.
    For $(2)$, consider generic line $l\subset\mathbb{P}^2$, its preimage is a hyperplane $H\subset \mathbb{P}^9$.
    By B\'ezout theorem, 
    \[\deg\pi(C_\ell)=|\pi(C_\ell)\cap l|=|\pi(H\cap C_\ell)|\leq |C_\ell\cap H|\leq \deg C_\ell \leq 15.\]

    Finally, taking a generic affine chart of $\mathbb{P}^2$ containing all the projected points, we reduce the incidence problem from $\mathbb{P}^9$ to $\mathbb{C}^2$.
    Applying Theorem \ref{thm:incidence} with $k=2, s=5$, we obtain 
    \begin{align*} 
        |\mathcal{I}_{ij}|&\lesssim |\mathcal{P}|^{2/3}|\mathcal{C}|^{2/3}+|\mathcal{P}|+|\mathcal{C}|\\
        &\lesssim|\mathcal{L}_j|^{2/3}|\mathcal{L}_i|^{2/3}+|\mathcal{L}_j|+|\mathcal{L}_i|\\
        &\lesssim L^{4/3}.
    \end{align*}
    Thus we finish the proof of Theorem \ref{thm:cubic2rich}.

    \begin{remark}
        We remark that the techniques presented in this section have the potential to be applied to incidence geometric problems involving other algebraic varieties.
        More generally, their combination with polynomial decomposition likewise holds promise for solving incidence geometric problems in Euclidean space.
    \end{remark}

    \section{Proof of Theorem \ref{thm:incidence}}\label{sec:incidence}
    In this section, we will prove Theorem \ref{thm:incidence} in three steps.

    \noindent{\bf{Step I.}} Veronese embedding.
    
    Fix $m$ points $\mathcal{P}$ and $n$ curves $\mathcal{C}$ such that $(\mathcal{P},\mathcal{C})$ has $k$ degree of freedom and multiplicity type $s$.
    We write $I:=\mathcal{I}(\mathcal{P},\mathcal{C})$ for simplicity.
    Without loss of generality, assume $I\gg m+n$.
    By pigeonholing, we can assume each point lies on at least $\frac{I}{4m}$ curves and each curve contains at least $\frac{I}{4n}$ points.
    Choose $d:=\lfloor\frac{I}{100nkD}\rfloor$ and consider Veronese embedding
    \begin{align*} 
        \Phi:\mathbb{C}^2&\to\mathbb{C}^N,\quad N=\binom{d+2}{2},\\
        (x,y)&\mapsto(x^iy^j)_{i+j\leq d}.
    \end{align*}
    We claim that $\Phi(\mathcal{P})$ spans $\mathbb{C}^N$.
    Otherwise, there exists linear functional $\Lambda$ such that 
    \[\Lambda(\Phi(p))=0,\quad\forall p\in\mathcal{P}.\]
    Thus $F(x,y):=\Lambda(\Phi(x,y))=\sum_{i+j\leq d}a_{ij}x^iy^j$ is a nonzero polynomial of degree at most $d$ vanishing on $\mathcal{P}$.
    Without loss of generality, we can assume $F$ is the vanishing polynomial of minimal degree.
    Since $\frac{I}{4n}>Dd\geq \deg F\cdot \deg C$, by B\'ezout's theorem, $F$ vanishes identically on each curve $C\in\mathcal{C}$.
    Moreover, every point $p\in\mathcal{P}$ lies on at least two distinct irreducible components of $Z(F)$.
    Hence 
    \[\nabla F(p)=0,\]
    which contradicts the minimality of $F$.
    
    Now we introduce a broad-narrow lemma to reduce the concentration of lifted points.
    \begin{lemma}\label{lem:broadnarrow}
        Suppose that $x_1,\dots,x_m$ spans $\mathbb{C}^N$.
        Then there exists an nonzero linear transform $A$ such that the following holds.
        For $Ax_i\neq 0$, denote $v_i:=\frac{Ax_i}{|Ax_i|}$.
        We have 
        \begin{equation}\label{eq:bdavg}
            \sum_{i:Ax_i\neq 0}|\left<v_i,u\right>|^2\leq \frac{m}{N}
        \end{equation}
        holds for any unit vector $u\in\mathbb{C}^N$.
    \end{lemma}
    \begin{remark}
        We can consider $A$ maps $x_i$ to the orthonormal basis $e_i$ of $\mathbb{C}^N$ for $1\leq i\leq N$.
        Then by Parseval identity, 
        \[\sum_{i=1}^N|\left<v_i,u\right>|^2=1.\]
        If $\{x_i\}_{i=1}^m$ are not concentrated on any direction., we may image an average 
        \[\sum_{i=1}^m|\left<v_i,u\right>|^2=\frac{m}{N}\]
        holds.
        We remark that this case maybe a special case of Brascamp-Lieb inequality.

        If the directions of $\{x_i\}_{i=1}^m$ are concentrated, then we can add the concentrated directions into the kernel of $A$.
        Thus the inequality holds.
    \end{remark}
    \begin{proof}[Proof of Lemma \ref{lem:broadnarrow}]
        We prove it by taking induction on $N$.
        Without loss of generality, we can assume $x_i\neq 0$ for all $1\leq i\leq m$.
        When $N=1$, the lemma is trivial.
        Now we assume the lemma holds for $N-1$ dimension.

        \smallskip

        \noindent{\bf{Narrow case.}}
        Suppose there exists a non-empty linear subspace $W\subset\mathbb{C}^N$ such that 
        \[|\{i:x_i\in W\}|\geq \frac{\dim W}{N}m.\]
        Denote $\pi_W$ as the orthogonal projection onto $W^\perp$.
        Then 
        \[|\{i:\pi_W(x_i)\neq 0\}=m-|\{i:x_i\in W\}| \leq m-\frac{\dim W}{N}m=\frac{\dim W^\perp}{N}m.\]
        Since $\{\pi_W(x_i)\}_{i:\pi_W(x_i)\neq 0}$ spans $W^\perp$, by the induction hypothesis, there exists a nonzero linear transform $B:W^\perp\to W^\perp$ such that 
        \[\sum_{i: B\pi_W(x_i)\neq 0}\left|\left<\frac{B\pi_W(x_i)}{|B\pi_W(x_i)|},u\right>\right|^2\leq \frac{m}{N}\]
        holds for any unit vector $u\in W^\perp$.
        Taking $A=B\circ \pi_W$, we obtain (\ref{eq:bdavg}).

        \smallskip 

        \noindent{\bf{Broad case.}}
        Suppose that for any nonempty linear subspace $W\subset\mathbb{C}^N$, we have 
        \[|\{i:x_i\in W\}|< \frac{\dim W}{N}m.\]
        We claim that there exists an invertible linear transform $A$ such that 
        \[\sum_{i=1}^m|\left<v_i,u\right>|^2=\frac{m}{N}\]
        holds for any unit vector $u\in\mathbb{C}^N$.

        For any $\varepsilon>0$, consider 
        \[F_\varepsilon(A)=\frac{|\det A|^{\frac{2m}{N}}}{\prod_{i=1}^m(\varepsilon+|Ax_i|^2)}\]
        for all linear transform $A$ satisfying $\|A\|\leq 1$.
        By compactness, there exists $A_\varepsilon$ maximizing $F_\varepsilon$ with $\|A_\varepsilon\|=1$.
        
        Now fix any unit vector $u\in\mathbb{C}^N$.
        Denote $P_u$ as the orthogonal projection onto $\mathbb{C}u$.
        For $0<t<1$, let 
        \[A_\varepsilon(t):=({\rm{Id}}-tP_u)A_\varepsilon.\]
        Since $\|A_\varepsilon(t)\|\leq 1$, by the maximality of $A_\varepsilon$, we have 
        \[F_\varepsilon (A_\varepsilon(t))\leq F_\varepsilon(A_\varepsilon).\]
        Note that $\det A_\varepsilon(t)=(1-t)\det A_\varepsilon$ and 
        \[|A_\varepsilon(t)x_i|^2=|A_\varepsilon x_i|^2-(2t-t^2)|\left<A_\varepsilon x_i,u\right>|^2.\]
        Consequently,
        \begin{align*} 
            0&\geq\frac{\opd }{\opd t}\bigg|_{t=0^+}\log F_\varepsilon (A_\varepsilon(t))\\
            &=-\frac{2m}{N}+2\sum_{i=1}^m\frac{|\left<A_\varepsilon x_i,u\right>|^2}{\varepsilon+|A_\varepsilon x_i|^2}. 
        \end{align*}
        Hence 
        \[\sum_{i=1}^m\frac{|\left<A_\varepsilon x_i,u\right>|^2}{\varepsilon+|A_\varepsilon x_i|^2}\leq \frac{m}{N}.\]
        Since $\|A_\varepsilon\|\leq 1$, passing to a subsequence as $\varepsilon\to 0$, we can assume $A_\varepsilon\to A,\; \|A\|=1$.
        Because $A_\varepsilon$ is independent to the choice of $u$, we obtain
        \begin{equation}\label{eq:halfbd}
            \sum_{i:Ax_i\neq 0}|\left<v_i,u\right>|^2\leq \frac{m}{N}
        \end{equation}
        holds for any unit vector $u\in\mathbb{C}^N$

        Suppose $\dim \ker A=k>0$.
        Choose an orthonormal basis $e_1,\dots,e_{N-k}$ of ${\rm{Im}} A$.
        By Parseval identity and (\ref{eq:halfbd}), we have 
        \[|\{i:Ax_i\neq 0\}|=\sum_{i:Ax_i\neq 0}\sum_{j=1}^{N-k}|\left<v_i,e_j\right>|^2\leq \frac{m}{N}(N-k).\]
        By rank-nullity theorem, 
        \[|\{i:x_i\in\ker A\}|\geq m-\frac{m}{N}(N-k)=\frac{k}{N}m,\]
        which is a contradiction.
        Hence $A$ is invertible.

        For any unit vector $u\in\mathbb{C}^N$, extend it to an orthogonal basis $e_1,\dots, e_N$ of $\mathbb{C}^N$ with $e_1=u$.
        Applying Parseval identity and (\ref{eq:halfbd}) again, we conclude that 
        \[m=\sum_{i=1}^m|v_i|^2=\sum_{j=1}^N\sum_{i=1}^m|\left<v_i,e_j\right>|^2\leq \sum_{j=1}^N \frac{m}{N}=m.\]
        Thus the equality must hold throughout.
        In particular, we have 
        \[\sum_{i=1}^m|\left<v_i,u\right>|^2=\frac{m}{N}.\]
    \end{proof}

    Applying Lemma \ref{lem:broadnarrow} to $\Phi(\mathcal{P})$.
    We obtain a nonzero $A$ such that following holds.
    Denote
    \[\mathcal{P}':=\{p\in\mathcal{P}:A\Phi(p)\neq0\},\; v_p:=\frac{A\Phi(p)}{|A\Phi(p)|},\; p\in\mathcal{P}'.\]
    Then $\mathcal{P}'\neq \varnothing$.
    And for any $v_p$, we have 
    \begin{equation}\label{eq:BN}
        \sum_{q\in\mathcal{P}'}|\left<v_p,v_q\right>|^2\leq \frac{m}{N}.
    \end{equation}
    
    \medskip 

    \noindent{\bf{Step II.}} Counting along curves.

    We can write $A\Phi(x,y)=(F_1(x,y),\dots, F_N(x,y))$, where $F_i$ is polynomial of degree at most $d$.
    For curve $C\in\mathcal{C}$ meets $p_0\in\mathcal{P}'$, there exists $F_i$ such that $F_i(p_0)\neq 0$.
    Hence $C\not\subset Z(F_i)$.
    On the other hand, 
    \[C\cap (\mathcal{P}\setminus \mathcal{P}')\subset C\cap Z(F_i).\]
    By B\'ezout's theorem, 
    \[|C\cap (\mathcal{P}\setminus \mathcal{P}')|\leq |C\cap Z(F_i)|\leq Dd.\]
    Therefore, 
    \[|C\cap\mathcal{P}'|\geq \frac{I}{4n}-Dd.\]
    Moreover, since the restriction of degree $d$ polynomial on $C$ is determined by $Dd+1$ points, we have
    \[\dim {\rm{span}}\{v_p:p\in C\cap \mathcal{P}'\}\leq \dim{\rm{span}}\{\Phi(p):p\in C\}\leq Dd+1.\]
    Since $\frac{I}{4n}-Dd\geq k(Dd+1)$, by Welch bound,
    \[\sum_{p,q\in C\cap\mathcal{P}'}|\left<v_p,v_q\right>|^2\geq \frac{|C\cap\mathcal{P}'|^2}{Dd+1}\geq k|C\cap\mathcal{P}'|.\]
    Summing all $C\in\mathcal{C}$ up, we obtain 
    \begin{equation}\label{eq:curvecount}
        \sum_{C\in\mathcal{C}}\sum_{p,q\in C\cap\mathcal{P}'}|\left<v_p,v_q\right>|^2\geq kI',
    \end{equation}
    where $I'=\mathcal{I}(\mathcal{P}',\mathcal{C})$.

    \medskip 

    \noindent{\bf{Step III.}} Counting along points.

    If $k=2$, then by (\ref{eq:BN}) and (\ref{eq:curvecount}), we have 
    \begin{align} 
        2I'&\leq \sum_{C\in\mathcal{C}}\sum_{p,q\in C\cap\mathcal{P}'}|\left<v_p,v_q\right>|^2 \notag\\
        &=\sum_{C\in\mathcal{C}}\sum_{p\in\mathcal{C}'}1+\sum_{C\in\mathcal{C}}\sum_{\substack{p,q\in\mathcal{C}'\\ p\neq q}}|\{C\in\mathcal{C}:p,q\in C\}|\left<v_p,v_q\right>|^2 \label{eq:whitney}\\
        &\leq I'+s\sum_{p,q\in\mathcal{\mathcal{P}'}}|\left<v_p,v_q\right>|^2 \notag\\
        &\leq I'+s|\mathcal{P}'|\frac{m}{N}.\notag
    \end{align}
    Combine it with $I'=\sum_{p\in\mathcal{P}'}|\{C\in\mathcal{C}:p\in C\}|\geq \frac{I}{4m}|\mathcal{P}'|$, we obtain
    \begin{equation}\label{eq:k2final}
        \frac{I}{4m}\leq \frac{I'}{|\mathcal{P}'|}\leq s\frac{m}{N}\lesssim \frac{mn^2}{I^2}.
    \end{equation}
    Thus 
    \[I\lesssim m^{2/3}n^{2/3}.\]

    For $k>2$, we need to find a replacement of (\ref{eq:whitney}).
    We claim that 
    \begin{equation}\label{eq:crossing}
        \sum_{i}a_i\leq k-2+\sum_{|J|=k-1}\prod_{j\in J}a_j,\quad 0\leq a_i\leq 1.
    \end{equation}
    To prove (\ref{eq:crossing}), it suffices to consider $a_i\in\{0,1\}$.
    Then (\ref{eq:crossing}) becomes 
    \[l\leq k-2+\binom{l}{k-1},\quad l=|\{i:a_i=1\}|,\]
    which is trivial.

    Fix $p\in\mathcal{P}'$.
    Applying (\ref{eq:crossing}) for $a_q:=|\left<v_p,v_q\right>|^2$, $q\in C\cap(\mathcal{P}'\setminus \{p\})$, we obtain 
    \[-1+\sum_{q\in C\cap \mathcal{P}'}|\left<v_p,v_q\right>|^2\leq k-2+ \sum_{\substack{J\subset C\cap(\mathcal{P}'\setminus \{p\}) \\|J|=k-1}}\prod_{q\in J}|\left<v_p,v_q\right>|^2.\]
    Sum all curves $C\ni p$, we obtain 
    \begin{align*} 
        \sum_{C\ni p}\sum_{q\in C\cap \mathcal{P}'}|\left<v_p,v_q\right>|^2&\leq (k-1)|\{C\in\mathcal{C}:p\in C\}|+\sum_{\substack{J\subset C\cap(\mathcal{P}'\setminus \{p\}) \\|J|=k-1}}|\{C\in\mathcal{C}:\{p\}\cup J\subset C\}|\prod_{q\in J}|\left<v_p,v_q\right>|^2\\
        &\leq (k-1)|\{C\in\mathcal{C}:p\in C\}|+s\sum_{\substack{J\subset C\cap(\mathcal{P}'\setminus \{p\}) \\|J|=k-1}}\prod_{q\in J}|\left<v_p,v_q\right>|^2\\
        &\leq (k-1)|\{C\in\mathcal{C}:p\in C\}|+s\left(\sum_{q\in\mathcal{P}'}|\left<v_p,v_q\right>|^2\right)^{k-1}\\
        &\leq(k-1)|\{C\in\mathcal{C}:p\in C\}|+s\left(\frac{m}{N}\right)^{k-1}.
    \end{align*}
    Summing all $p\in\mathcal{P}'$ up and then applying (\ref{eq:curvecount}), we obtain 
    \[kI'\leq \sum_{p\in\mathcal{P}'}\sum_{C\ni p}\sum_{q\in C\cap \mathcal{P}'}|\left<v_p,v_q\right>|^2\leq (k-1)I'+s|\mathcal{P}'|\left(\frac{m}{N}\right)^{k-1}.\]
    Thus 
    \[I'\leq s|\mathcal{P}'|\left(\frac{m}{N}\right)^{k-1}.\]
    Similar as (\ref{eq:k2final}), we obtain 
    \[I\lesssim m^{\frac{k}{2k-1}}n^{\frac{2k-2}{2k-1}}.\]

    \section*{Acknowledgements}
    This project was supported by the National Key R\&D program of China: No.2022YFA1005700. C. Miao was supported by NSFC Grant 12371095 and 12531005.
    The authors would like to thank Daniel Huybrechts for his book \cite{zbMATH07671697}, where we learnt a lot about cubic threefolds.
    The authors would like to thank Yumin He for introducing Guth's paper \cite{zbMATH06843455} to us.
    The authors would like to thank the organisers and participants of the Advanced Seminar on Harmonic Analysis at Peking University for providing a stimulating mathematical environment.

    \textit{AI Declaration:}
    The authors used ChatGPT-6.3-Astra for grammatical and typesetting corrections throughout the paper.
    The authors also used AI to construct the explicit example which show the sharpness of Theorem \ref{thm:cubic2rich} following the birational projection from singular point.
    The authors carefully checked all AI-generated text and revised it substantially to ensure correctness and clarity.

    \bibliographystyle{alpha}
    \bibliography{bibli}
\end{document}